\documentclass[12pt]{article}
\usepackage{arxiv}
\usepackage[T1]{fontenc}
\usepackage[utf8]{inputenc}
\usepackage[T1]{fontenc}
\usepackage{amsmath}
\usepackage{amsfonts,amssymb}
\usepackage{amsthm}
\usepackage{graphicx}
\usepackage{float}
\usepackage{booktabs}
\usepackage[shortlabels]{enumitem}
\usepackage{amsopn}
\usepackage{mathtools}
\usepackage{xcolor}
\usepackage{hyperref}
\usepackage[capitalize,nameinlink]{cleveref}
\usepackage{microtype} 
\usepackage{ragged2e} 
\usepackage{etoolbox}
\AtBeginEnvironment{abstract}{\justifying}
\hypersetup{colorlinks=true,linkcolor=blue,citecolor=red!70!black,urlcolor=magenta!80!black,filecolor=blue}
\hypersetup{hypertexnames=false}% avoids duplicate figure/table anchors produced with the caption code of iopjournal.cls
\hypersetup{
  pdftitle={Joint identification of microbubble density and tissue nonlinearity in a time-periodic Westervelt--bubble model},
  pdfauthor={D. T. Truong, T. N. V. Ke, C. M. Phan, T. N. Luan}
}
\theoremstyle{plain}
\newtheorem{theorem}{Theorem}[section]
\newtheorem{lemma}[theorem]{Lemma}

\newtheorem{proposition}[theorem]{Proposition}
\newtheorem{definition}[theorem]{Definition}
\newtheorem{assumption}[theorem]{Assumption}
\theoremstyle{definition}

\newtheorem{example}[theorem]{Example}
\numberwithin{equation}{section}
\crefname{assumption}{Assumption}{Assumptions}
\Crefname{assumption}{Assumption}{Assumptions}
\Crefname{section}{Section}{Sections}
\Crefname{subsection}{Subsection}{Subsections}
\Crefname{figure}{Figure}{Figures}
\Crefname{table}{Table}{Tables}

\makeatletter
\let\\\@normalcr
\makeatother

\newlist{thmlist}{enumerate}{2}
\setlist[thmlist,1]{label=\roman*),leftmargin=*,itemsep=1pt,topsep=2pt}
\setlist[thmlist,2]{label=\alph*),leftmargin=*,itemsep=0pt,topsep=1pt}

\newcommand{\RR}{\mathbb{R}}
\newcommand{\CC}{\mathbb{C}}
\newcommand{\NN}{\mathbb{N}}
\newcommand{\ZZ}{\mathbb{Z}}
\newcommand{\MM}{\mathbb{M}}
\newcommand{\ii}{\mathrm{i}}
\newcommand{\dd}{\,\mathrm{d}}
\newcommand{\Lm}{\mathcal{L}_m}
\newcommand{\Aop}{\mathcal{A}}
\newcommand{\Ff}{\mathbb{F}}
\newcommand{\per}{\mathrm{per}}
\newcommand{\Dbar}{\overline{D}}
\DeclareMathOperator{\trS}{tr_\Sigma}
\DeclareMathOperator{\nsp}{nsp}
\DeclareMathOperator{\Proj}{Proj}
\DeclareMathOperator{\supp}{supp}
\DeclareMathOperator{\Real}{Re}
\DeclareMathOperator{\Imag}{Im}

\usepackage{cite}
\newcommand{\orcid}[1]{\,\href{https://orcid.org/#1}{\includegraphics[height=0.85em]{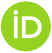}}}
\renewcommand{\keywords}[1]{\par\medskip\noindent\textbf{Keywords:} #1\par}

\title{Joint identification of microbubble density and tissue nonlinearity in a time-periodic Westervelt--bubble model}
\renewcommand{\shorttitle}{Microbubble density and tissue nonlinearity in a Westervelt--bubble model}
\renewcommand{\headeright}{}
\makeatletter
\renewcommand{\@maketitle}{%
  \vbox{%
    \hsize\textwidth
    \linewidth\hsize
    \vskip 0.1in
    \centering
    {\LARGE\sc \@title\par}
    \vskip 0.25in
    \def\And{\end{tabular}\hfil\linebreak[0]\hfil\begin{tabular}[t]{c}\bf\rule{\z@}{24\p@}\ignorespaces}
    \def\AND{\end{tabular}\hfil\linebreak[4]\hfil\begin{tabular}[t]{c}\bf\rule{\z@}{24\p@}\ignorespaces}
    \begin{tabular}[t]{c}\bf\@author\end{tabular}%
    \vskip 0.3in
  }
}
\makeatother
\date{}

\author{%
Duc Toan Truong$^{1,2}$\orcid{0000-0001-5562-621X} \quad
Thanh Ngo Vo Ke$^{3}$ \quad
Chi M. Phan$^{4}$\orcid{0000-0002-1565-8193} \quad
Tran Nhat Luan$^{5,*}$\orcid{0000-0002-1030-5540}
\AND
\normalfont\small
$^1$Laboratory for Chemical Computation and Modeling, Institute for Computational Science and Artificial Intelligence,\\
\normalfont\small Van Lang University, Ho Chi Minh City 70000, Vietnam\\
\normalfont\small $^2$Faculty of Applied Technology, Van Lang School of Technology, Van Lang University, Ho Chi Minh City 70000, Vietnam\\
\normalfont\small $^3$Institute of Engineering, HUTECH University, Ho Chi Minh City 70000, Vietnam\\
\normalfont\small $^4$Discipline of Chemical Engineering, WASM, Curtin University, Perth 6045, Australia\\
\normalfont\small $^5$Center for Environmental Intelligence, VinUniversity, Hanoi 10000, Vietnam\\[4pt]
\normalfont\small $^*$Corresponding author: \texttt{luan.tn@vinuni.edu.vn}\\
\normalfont\small \texttt{toan.truongduc@vlu.edu.vn}, \texttt{nvk.thanh@hutech.edu.vn}, \texttt{C.Phan@curtin.edu.au}
}

\begin{document}
\maketitle

\begin{abstract}
\justifying
\noindent Contrast-enhanced ultrasound uses microbubbles whose nonlinear oscillations generate higher harmonics. We study the joint recovery of the microbubble density and the tissue nonlinearity coefficient from time-periodic pressure traces on part of the boundary. The forward model couples a strongly damped Westervelt equation with a pointwise ordinary differential equation for the bubble volume. We linearize at a separable reference state generated by two excitations of different amplitudes. At every harmonic the two unknowns enter through a source matrix of size two, whose bubble column is a Fourier coefficient of the periodic bubble response and depends nonlinearly on the amplitude. We prove that this matrix is invertible for every amplitude pair outside a countable set. Inverting it separates the unknowns harmonic by harmonic. Unique continuation, a Paley--Wiener bound and Jensen's formula then yield injectivity of the linearized data map on a known region of interest, for every value of the boundary damping parameter. It suffices that the counting function of the observed harmonics grows faster than a square root along a subsequence, because strong damping makes the wavenumbers complex. We add Lipschitz stability on finite-dimensional subspaces, an explicit noise amplification factor for the density channel, which is smallest near the bubble resonance when the damping is weak, and a conditional convergence result for an all-at-once frozen Newton method. Numerical experiments confirm the predicted resonance gain under absolute noise and show that the density is reconstructed only coarsely.
\end{abstract}

\keywords{Inverse problems $\cdot$ nonlinear acoustics $\cdot$ Westervelt equation $\cdot$ contrast-enhanced ultrasound $\cdot$ microbubbles $\cdot$ time-periodic solutions $\cdot$ multiharmonic $\cdot$ linearized uniqueness $\cdot$ frozen Newton method}

\noindent\textbf{MSC (2020):} 35R30 $\cdot$ 35L72 $\cdot$ 35B10 $\cdot$ 76Q05 $\cdot$ 92C55 $\cdot$ 65M32

%=====================================================================
\section{Introduction}\label{sec:intro}
%=====================================================================
Ultrasound contrast agents are suspensions of gas microbubbles of a few micrometres in radius. Under insonification the bubbles oscillate nonlinearly, and close to their resonance they scatter far more strongly than tissue. Their nonlinear response therefore generates higher harmonics, which carry information on the bubble distribution. Tissue itself is also acoustically nonlinear. Consequently, a quantitative contrast-enhanced image should separate two effects: the local bubble density and the nonlinearity coefficient of the tissue.

Three lines of work meet in this problem.\\
\noindent (a) \emph{Periodic nonlinear acoustics.} Time-periodic excitation is natural in ultrasound, since transducers emit nearly periodic signals. Well-posedness of the periodic Westervelt equation with spatially varying coefficients and a multiharmonic solver were obtained in \cite{RK25}. The Jordan--Moore--\allowbreak Gibson--\allowbreak Thompson (JMGT) equation was analysed in the frequency domain in \cite{K25a,K25b}. For bubbly media, Nikoli\'c and Rauscher derived models that couple the Westervelt equation with an ordinary differential equation (ODE) for the bubble volume \cite{NR24}. They then proved existence of periodic solutions for this system and designed multiharmonic algorithms \cite{NR25}. In their outlook they name the reconstruction of a spatially varying bubble density $n_0(x)$ and of the nonlinearity parameter as open inverse problems \cite{NR25}.\\
\noindent (b) \emph{Identification of the nonlinearity coefficient.} Recovery of the nonlinearity coefficient from boundary data was studied for Westervelt-type models in \cite{AUZ22,KR21}. In the frequency domain, Kaltenbacher and Rundell used a separable reference state and the harmonics it generates \cite{KR23}. This approach was extended to the JMGT equation \cite{K25a}, to the joint recovery of nonlinearity and sound speed \cite{K25b}, and to three coefficients of the periodic Westervelt equation \cite{RK26}. Acosta and Palacios recovered wave speed, diffusivity and nonlinearity simultaneously from the full Robin-to-Dirichlet map, using complex time-periodic solutions \cite{AP25}. Convergence of Newton-type and variational methods under a range invariance condition was established in \cite{K23}.\\
\noindent (c) \emph{Bubbles as contrast agents.} In linear acoustics, Sini and coauthors analysed imaging with bubbles injected at nearly resonating frequencies \cite{DGS21}. Their model treats bubbles as small inclusions with contrasting density and bulk modulus. The nonlinear bubble dynamics of \cite{NR24,NR25} is not part of that setting.\\
\noindent We consider the Westervelt--ODE system of \cite{NR25} with unknown coefficients $n_0(x)$ and $\eta(x)$, both supported in a known region of interest $\Dbar$. The data are the pressure traces on an open part $\Sigma$ of the boundary for two periodic excitations $A_1\varphi\psi$ and $A_2\varphi\psi$ that differ only in amplitude. We linearize at $(n_0,\eta)=(0,0)$. Since $\varphi\equiv1$ on $D$, the reference bubble volume on $D$ is the periodic solution $W(A;t)$ of the full nonlinear bubble ODE, independent of $x$. Consequently, at each harmonic $m$ the two unknowns enter through a $2\times2$ matrix $M_m$ with columns $A_i^2\widehat{(\psi^2)}_m$ and $c^2\rho_0\widehat W_m(A_i)$. Inverting $M_m$ separates the channels. Each separated channel then solves a Helmholtz equation with a complex wavenumber, a source supported in $\Dbar$ and vanishing Cauchy data on $\Sigma$.

\noindent\textbf{Contributions.}
\begin{enumerate}[(C1),leftmargin=*,itemsep=1pt]
\item To the best of our knowledge, this is the first inverse-problem analysis for the Westervelt--ODE system of Nikoli\'c and Rauscher \cite{NR25}. The bubble channel enters through the Fourier coefficients of the periodic solution of the nonlinear bubble ODE, and the quadratic bubble terms are kept exactly.
\item The bubble column of $M_m$ is not homogeneous in the amplitude. We prove that $\det M_m\neq0$ for every $A_1\neq0$ and all $A_2$ outside a countable set (\Cref{lem:det}).
\item We prove injectivity of the linearized data map for every $\beta\ge0$ (\Cref{thm:main}). The set of observed harmonics only has to satisfy the counting condition \eqref{eq:C}.
\item We give an explicit noise amplification factor for the density channel and its dependence on the distance between $m\omega$ and the bubble resonance (\Cref{prop:noise}).
\item In the all-at-once frozen Newton framework, the residual of the quadratic bubble terms is absorbed into the ODE component of the range invariance relation (\Cref{prop:ri}).
\end{enumerate}

\noindent\textbf{Relation to previous work.} We now state precisely what is taken from earlier work and where our results are weaker. The $2\times2$ modulation matrix generated by two amplitudes has the same structure as the matrix of \cite[eq.~(3.13)]{K25b}; for $\zeta=\xi=0$ the two coincide after replacing the sound-speed channel by the density channel. Separable reference states, the all-at-once formulation and the frozen Newton method with a penalty operator come from \cite{KR23,K23,RK26}. Recovering a compactly supported source from data at infinitely many wavenumbers through the zeros of an entire function belongs to the multifrequency inverse source literature quoted in \cite{KR23}; our addition is the complex wavenumber $\Psi(m)^{1/2}$ and the square-root counting condition. We give a self-contained argument based on channel separation at real harmonics and zero counting. The location of the peak of a damped oscillator response is classical, and \Cref{lem:bubble,lem:Lm,lem:uc} are standard; we include short proofs for completeness. Compared with \cite{AP25}, our uniqueness is only linearized, $c$ and $b$ are known, and the support of the unknowns must lie in a known set $\Dbar$. Compared with \cite{K25a,K25b}, we prove no stability in infinite dimensions; we only obtain Lipschitz stability on finite-dimensional subspaces. Compared with \cite{RK26}, we do not need a nonvanishing spatial profile of the excitation, but we pay with the assumption that $\Dbar$ is known.

\noindent\textbf{Organization:} \Cref{sec:model} sets up the model and the forward problem. \Cref{sec:lin} derives the linearization and the matrix $M_m$. \Cref{sec:unique} proves uniqueness, and \Cref{sec:stab} gives stability and noise amplification. \Cref{sec:newton} treats the frozen Newton method, \Cref{sec:num} reports numerical experiments, and \Cref{sec:concl} lists open questions.

%=====================================================================
\section{Model, reference state and forward problem}\label{sec:model}
%=====================================================================
\subsection{The model}
Let $T>0$ and $\omega=2\pi/T$. Following \cite[eq.~(1)]{NR25}, the acoustic pressure $p$ and the bubble volume perturbation $v$ satisfy the system
\begin{equation}\label{eq:model}
\begin{aligned}
&p_{tt}-c^2\Delta p-b\Delta p_t=\eta(x)(p^2)_{tt}+c^2\rho_0n_0(x)v_{tt}+h &&\text{in }\Omega\times(0,T),\\
&v_{tt}+\delta\omega_0v_t+\omega_0^2v=\zeta v^2+\xi(2vv_{tt}+v_t^2)-\mu p &&\text{in }\Omega\times(0,T),\\
&\beta p_t+\gamma p+\partial_np=0 &&\text{on }\partial\Omega\times(0,T).
\end{aligned}
\end{equation}
In addition, $p,p_t,v,v_t$ are $T$-periodic \cite[eq.~(3)]{NR25}. Here $\delta=4\nu/(\omega_0R_0^2)$ and $\omega_0=(3\kappa P_0/(\rho_0R_0^2))^{1/2}$, where $R_0$ is the equilibrium radius, $\kappa$ the adiabatic exponent, $P_0$ the ambient pressure and $\nu$ the kinematic viscosity \cite{NR25}.

\begin{assumption}[G]\label{ass:G}
$\Omega\subset\RR^d$, $d\in\{2,3\}$, is a bounded connected domain with $C^{1,1}$ boundary. The constants $c,b,\gamma,\delta,\omega_0,\rho_0,\mu>0$, $\beta\ge0$ and $\zeta,\xi\in\RR$ are known. The set $D\Subset\Omega$ is open, nonempty and known, $\Omega\setminus\Dbar$ is connected, and $R_D:=\max_{x\in\Dbar}|x|$; hence $R_D>0$. The observation set $\Sigma\subset\partial\Omega$ is nonempty and relatively open.
\end{assumption}

\noindent\textbf{Fourier convention.} For a $T$-periodic $u$ we write $\hat u_m=T^{-1}\int_0^Tu(t)e^{-\ii m\omega t}\dd t$, $m\in\ZZ$. Then $\widehat{(u_{tt})}_m=-m^2\omega^2\hat u_m$. Note that \cite[eq.~(12)]{NR25} uses $u^N_m=2\hat u_m$ for $m\ge1$. We set $\|u\|^2_{H^2_\per}:=T\sum_m(1+m^2\omega^2+m^4\omega^4)|\hat u_m|^2$, and we define
\begin{equation}\label{eq:notation}
\begin{gathered}
d_m:=\omega_0^2-m^2\omega^2+\ii m\omega\delta\omega_0,\qquad L_0w:=w''+\delta\omega_0w'+\omega_0^2w,\\
Q(u,w):=\zeta uw+\xi(uw''+u''w+u'w'),\\
\Psi(m):=\frac{m^2\omega^2}{c^2+\ii m\omega b},\qquad \sigma_m:=\gamma+\ii m\omega\beta .
\end{gathered}
\end{equation}
Hence $Q(v,v)=\zeta v^2+\xi(2vv''+v'^2)$. The harmonic operator is $\Lm:=-m^2\omega^2-(c^2+\ii m\omega b)\Delta=-(c^2+\ii m\omega b)(\Delta+\Psi(m))$ with boundary operator $\partial_n+\sigma_m$. For a set $\MM\subset\NN=\{1,2,\dots\}$ we write $N_\MM(R):=\#\{m\in\MM:m\le R\}$.

\subsection{Reference state and the periodic bubble response}
\begin{assumption}[R]\label{ass:R}
The reference coefficients are $(n_0,\eta)=(0,0)$. The spatial profile $\varphi\in C_c^\infty(\Omega)$ satisfies $0\le\varphi\le1$ and $\varphi\equiv1$ on $D$. The temporal profile $\psi\in C^\infty_\per(0,T)$ is real. For an amplitude $A$ we set $p^0=A\varphi\psi$, generated by the designed source $h:=(\partial_{tt}-c^2\Delta-b\partial_t\Delta)p^0$, and $v^0(x,\cdot)=W(A\varphi(x);\cdot)$, where $W(a;\cdot)$ is the small periodic solution of
\begin{equation}\label{eq:W}
L_0W=Q(W,W)-\mu a\psi .
\end{equation}
Two amplitudes $A_1\neq A_2$, both nonzero, are used with the same $\varphi,\psi$. We write $s_m:=\widehat{(\psi^2)}_m$, $\widehat W_m(A):=\widehat{W(A)}_m$ and $\hat\chi_m:=-\mu\hat\psi_m/d_m$.
\end{assumption}

\noindent Since $\varphi$ and $\partial_n\varphi$ vanish on $\partial\Omega$, $p^0$ satisfies the Robin condition for every $\beta\ge0$. Since $\eta=n_0=0$, the pressure equation is linear and decoupled from $v$. Therefore $(p^0,v^0)$ solves \eqref{eq:model} at $(0,0)$. Moreover, $p^0=A\psi$ and $v^0=W(A)$ on $\Dbar$, independently of $x$.

\noindent Let $\ell:=\sup_{m\in\ZZ}(1+m^2\omega^2+m^4\omega^4)^{1/2}/|d_m|$. Since $\delta\omega_0>0$, we have $d_m\neq0$ and $|d_m|\sim m^2\omega^2$; hence $\ell<\infty$ and, with the norm of $H^2_\per$ defined above, $\|L_0^{-1}\|_{L^2\to H^2_\per}=\ell$. Since $H^2_\per(0,T)\hookrightarrow W^{1,\infty}(0,T)$, there is $q\ge0$ with $\|Q(u,w)\|_{L^2}\le q\|u\|_{H^2_\per}\|w\|_{H^2_\per}$. We put $a_1:=\ell\mu\|\psi\|_{L^2}$ and $A^*:=1/(4\ell qa_1)$, with $A^*=\infty$ if $q=0$. We define $W_1,W_2,\dots$ by $L_0W_1=-\mu\psi$ and $L_0W_k=\sum_{j=1}^{k-1}Q(W_j,W_{k-j})$ for $k\ge2$, and we let
\begin{equation}\label{eq:B}
B(z)=\sum_{k\ge1}B_kz^k:=\frac{1-\sqrt{1-4\ell qa_1z}}{2\ell q}.
\end{equation}

\begin{lemma}[periodic bubble response]\label{lem:bubble}
Let \Cref{ass:G,ass:R} hold. Then the following hold:
\begin{thmlist}
\item The series $W(A)=\sum_{k\ge1}A^kW_k$ converges absolutely in $H^2_\per$ for $|A|<A^*$, it solves \eqref{eq:W} with $a=A$, and every $W_k$ is real.
\item $\|W_k\|_{H^2_\per}\le B_k$ and $\|W(A)\|_{H^2_\per}\le B(|A|)<1/(2\ell q)$.
\item $W(A)$ is the unique solution of \eqref{eq:W} in the ball $\{\|W\|_{H^2_\per}<1/(2\ell q)\}$.
\item $\widehat W_m(A)=\sum_kA^k\hat w_{k,m}$ with $\hat w_{k,m}:=\widehat{(W_k)}_m$, where $|\hat w_{k,m}|\le T^{-1/2}B_k$ and $\hat w_{1,m}=\hat\chi_m$. The radius of convergence does not depend on $m$.
\item If $\zeta=\xi=0$, then $q=0$, $A^*=\infty$ and $W(A)=A\chi$ with $\hat\chi_m$ as above.
\end{thmlist}
\end{lemma}

\begin{proof}
Let $\alpha_k:=\|W_k\|_{H^2_\per}$. From the definitions of $\ell$ and $q$ we obtain $\alpha_1\le a_1$ and $\alpha_k\le\ell q\sum_{j<k}\alpha_j\alpha_{k-j}$. The coefficients $B_k$ satisfy these relations with equality, since $B=a_1z+\ell qB^2$. Hence $\alpha_k\le B_k$ by induction. The function $B$ is analytic for $|z|<A^*$ and has positive coefficients; therefore $\sum_k\alpha_k|A|^k\le B(|A|)<B(A^*)=1/(2\ell q)$. This gives absolute convergence and ii). The Cauchy product of two absolutely convergent series and the continuity of $Q$ give $Q(W,W)=\sum_kA^k\sum_{j<k}Q(W_j,W_{k-j})$. Applying $L_0$ termwise, we obtain \eqref{eq:W}. Since $\psi$ is real and $L_0,Q$ preserve real functions, every $W_k$ is real; this proves i). For iii), let $W,\tilde W$ solve \eqref{eq:W} in the ball. Then $L_0(W-\tilde W)=Q(W-\tilde W,W+\tilde W)$. Hence $\|W-\tilde W\|\le\ell q(\|W\|+\|\tilde W\|)\|W-\tilde W\|$ with a factor smaller than one, and therefore $W=\tilde W$. For iv) we use $|\hat u_m|\le T^{-1/2}\|u\|_{L^2}$ and $\hat w_{1,m}=-\mu\hat\psi_m/d_m$. For v), $q=0$ makes \eqref{eq:W} linear.
\end{proof}

\begin{lemma}[linearized bubble operator]\label{lem:bubbleinv}
Let $v\in H^2_\per(0,T)$ with $\|v\|_{H^2_\per}<1/(2\ell q)$, and let $L_vw:=L_0w-2Q(v,w)$. Then $L_v$ is an isomorphism from $H^2_\per$ onto $L^2$, and $\|L_v^{-1}\|\le\ell/(1-2\ell q\|v\|_{H^2_\per})$.
\end{lemma}
\begin{proof}
We have $\|L_0^{-1}2Q(v,\cdot)\|\le2\ell q\|v\|<1$. Hence the Neumann series converges, and $L_v=L_0(I-L_0^{-1}2Q(v,\cdot))$ is invertible with the stated bound.
\end{proof}

\subsection{Forward problem}
Let $X_p$ be the state space for the pressure in \cite[Proposition~1]{NR25}, and let $X_v:=H^2_\per(0,T;L^\infty(\Omega))$ as in \cite[Lemma~1]{NR25}. For $\beta=0$ we use $Y_0:=H^2_\per(L^2)\cap H^1_\per(\mathcal D(\Aop))$, where $\Aop=-\Delta$ with $\partial_nu+\gamma u=0$. The following results are routine extensions of \cite{NR25,RK25}; we include their proofs for completeness.

\begin{theorem}[periodic well-posedness]\label{thm:forward}
Let \Cref{ass:G} hold, let $\gamma>0$ and let $\eta,n_0\in L^\infty(\Omega)$. Then the following hold:
\begin{thmlist}
\item If $\beta>0$, there are $\bar h,\bar n,\varrho_p,\varrho_v>0$, depending on $\|\eta\|_{L^\infty}$, such that $\|h\|_{L^2(L^2)}\le\bar h$ and $\|n_0\|_{L^\infty}\le\bar n$ imply a unique solution $(p,v)$ of \eqref{eq:model} in the ball $B_{\varrho_p,\varrho_v}\subset X_p\times X_v$.
\item If $\beta=0$, assertion i) holds with $X_p$ replaced by $Y_0$.
\end{thmlist}
\end{theorem}
\begin{proof}
We first prove i). 
By \cite[Theorem~1]{NR25}, the assertion holds for constant $\eta\in\RR$. In that proof, $\eta$ appears only through $\eta(p^2)_{tt}$ in the fixed-point map and in the differences of iterates. Since $\eta$ does not depend on $t$, it commutes with $\partial_t^2$, and multiplication by $\eta$ is bounded on $L^2(L^2)$ with norm $\|\eta\|_{L^\infty}$. The embeddings \cite[eqs.~(2.1)--(2.4)]{RK25}, combined with interpolation \cite{LM72}, give $\|(p^2)_{tt}\|_{L^2(L^2)}\le C_E\|p\|_{X_p}^2$. Hence all estimates remain valid with $|\eta|$ replaced by $\|\eta\|_{L^\infty}$. The linear parts are \cite[Proposition~1 and Lemma~1]{NR25}, which do not involve $\eta$. Alternatively, the Westervelt part is covered by \cite[Theorem~3.2]{RK25}, which allows $\eta\in L^\infty(\Omega)$.

\noindent We now prove ii). 
Let $(\lambda_j,\phi_j)$ be the eigenpairs of $\Aop$, with $0<\lambda_1\le\lambda_2\le\dots$ since $\gamma>0$. The linear problem $p_{tt}+(c^2+b\partial_t)\Aop p=f$ is equivalent to $\Theta_{m,j}\hat p_{m,j}=\hat f_{m,j}$ with $\Theta_{m,j}:=(c^2+\ii m\omega b)\lambda_j-m^2\omega^2$. First, $|\Theta_{m,j}|\ge|\Imag\Theta_{m,j}|=|m|\omega b\lambda_j$. Second, $|\Theta_{m,j}|\ge C_0(m^2+\lambda_j)$ with $C_0:=\min\{\omega^2/4,c^2/2,\omega b/2,\omega^3b/(4c^2)\}$. Indeed, if $m^2\omega^2\ge2c^2\lambda_j$, then $|\Real\Theta_{m,j}|\ge m^2\omega^2/4+c^2\lambda_j/2$; otherwise $|\Theta_{m,j}|\ge|m|\omega b\lambda_j\ge\frac{\omega b}2\lambda_j+\frac{\omega^3b}{4c^2}m^2$; and for $m=0$, $\Theta_{0,j}=c^2\lambda_j$. Hence $(1+m^2)/|\Theta_{m,j}|$, $\lambda_j/|\Theta_{m,j}|$ and $|m|\lambda_j/|\Theta_{m,j}|$ are bounded. Parseval's identity then gives $\|p\|_{Y_0}\le C\|f\|_{L^2(L^2)}$ and uniqueness. Here $\mathcal D(\Aop)\subset H^2(\Omega)$ by elliptic regularity for the Robin problem on $C^{1,1}$ domains \cite[Chapter~2]{Gri11}. For the nonlinear problem we repeat the proof of i) with this estimate in place of \cite[Proposition~1]{NR25} and with $Y_0$ in place of $X_p$; $Y_0$ satisfies the same embeddings.
\end{proof}

\noindent\textbf{Amplitude threshold.} By \cite[Lemma~1]{NR25}, $L_0:X_v\to L^2(0,T;L^\infty(\Omega))$ is bijective with $\|L_0^{-1}f\|_{X_v}\le C_L\|f\|_{L^2(L^\infty)}$, where $C_L$ depends only on $\delta,\omega_0,T$. Let $q_v:=|\zeta|T^{1/2}+|\xi|(2+T^{1/2})$, and let $C_S$ be the constant of the embedding $H^2_\per(0,T)\hookrightarrow W^{1,\infty}(0,T)$. Let $\bar h,\varrho_p,\varrho_v$ be the constants of \Cref{thm:forward} at $\eta=0$. We fix $A_T\in(0,A^*)$ such that every $|A|\le A_T$ satisfies
\begin{thmlist}[label=\alph*)]
\item $2C_Lq_v(C_S+1)B(|A|)\le1/2$,
\item $|A|\,\|(\partial_{tt}-c^2\Delta-b\partial_t\Delta)(\varphi\psi)\|_{L^2(L^2)}\le\bar h$,
\item $|A|\,\|\varphi\psi\|_{X_p}\le\varrho_p/2$ and $(C_S+1)B(|A|)\le\varrho_v/2$.
\end{thmlist}
For $\beta=0$, $X_p$ is replaced by $Y_0$ in c).
Such $A_T$ exists, since $B$ is continuous and increasing with $B(0)=0$.

\begin{lemma}[reference state]\label{lem:refsol}
Let \Cref{ass:G,ass:R} hold and let $|A|\le A_T$. Then the following hold:
\begin{thmlist}
\item $L_{v^0}:X_v\to L^2(0,T;L^\infty(\Omega))$ is an isomorphism with $\|L_{v^0}^{-1}\|\le2C_L$.
\item $(p^0,v^0)$ lies in the ball $B_{\varrho_p,\varrho_v}$ and coincides with the solution of \Cref{thm:forward} at $(n_0,\eta)=(0,0)$.
\end{thmlist}
\end{lemma}
\begin{proof}
From the definition of the norm of $X_v$ we obtain $\|Q(u,w)\|_{L^2(L^\infty)}\le q_v\|u\|_{X_v}\|w\|_{X_v}$. Pointwise multiplication is continuous on the Banach algebra $L^\infty(\Omega)$; hence products of Bochner measurable functions are Bochner measurable. Since $0\le\varphi\le1$, we have $v^0=\sum_k(A\varphi)^k\otimes W_k$, with every term in $H^2(0,T;C(\overline\Omega))$. Consequently $\|v^0\|_{X_v}\le(C_S+1)B(|A|)$. 
We write $L_{v^0}=L_0(I-L_0^{-1}2Q(v^0,\cdot))$. From these bounds and condition a), we obtain $\|L_0^{-1}2Q(v^0,\cdot)\|_{X_v\to X_v}\le2C_Lq_v\|v^0\|_{X_v}\le1/2$. Hence the Neumann series converges in $\mathcal L(X_v)$, and i) follows. By conditions b) and c), $(p^0,v^0)\in B_{\varrho_p,\varrho_v}$ and $h$ is admissible. Since $(p^0,v^0)$ solves the system, the uniqueness part of \Cref{thm:forward} gives ii).
\end{proof}

\begin{theorem}[differentiability]\label{thm:frechet}
Let the assumptions of \Cref{thm:forward} and \Cref{ass:R} hold, and let $|A_i|\le A_T$, $i=1,2$. Then the following hold:
\begin{thmlist}
\item The solution map $S:(n_0,\eta)\mapsto(p,v)$ from a neighbourhood of $(0,0)$ in $L^\infty(\Omega)^2$ into $X_p\times X_v$, or into $Y_0\times X_v$ if $\beta=0$, is real analytic.
\item The derivative $(dp,dv)=S'(n_0^*,\eta^*)(dn_0,d\eta)$ is the periodic solution, subject to the Robin condition, of
\begin{equation}\label{eq:linsys}
\begin{aligned}
&\Lambda dp-2\eta^*(p^*dp)_{tt}-c^2\rho_0n_0^*dv_{tt}=d\eta(p^{*2})_{tt}+c^2\rho_0dn_0v^*_{tt},\\
&L_{v^*}dv+\mu dp=0,
\end{aligned}
\end{equation}
where $\Lambda:=\partial_{tt}-c^2\Delta-b\partial_t\Delta$. The data map is $F=\trS\circ\pi_p\circ S$, and $F'=\trS dp$.
\item At the reference state, $S'(0,0)$ extends continuously to $L^2(D)^2$.
\end{thmlist}
\end{theorem}
\begin{proof}
Let $E(p,v;n_0,\eta):=(\Lambda p-\eta(p^2)_{tt}-c^2\rho_0n_0v_{tt}-h,\;L_0v-Q(v,v)+\mu p)$ with values in $L^2(L^2)\times L^2(L^\infty)$. By the estimate of $(p^2)_{tt}$ in the proof of \Cref{thm:forward} and the product estimate for $Q$ in the proof of \Cref{lem:refsol}, $E$ is a continuous polynomial and hence real analytic. At $(p^0,v^0;0,0)$ we have $D_{(p,v)}E=\begin{psmallmatrix}\Lambda&0\\\mu&L_{v^0}\end{psmallmatrix}$. This operator is invertible, since $\Lambda$ is invertible \cite[Proposition~1]{NR25} (or by the proof of \Cref{thm:forward} ii)), $L_{v^0}$ is invertible on $X_v$ by \Cref{lem:refsol}, and $X_p\hookrightarrow L^2(L^\infty)$. Pointwise invertibility as in \Cref{lem:bubbleinv} would not suffice, because the norm of $L^2(0,T;L^\infty(\Omega))$ takes the supremum in $x$ before integrating in $t$. Near $(0,0)$ the perturbation is bounded by $C(\|\eta^*\|\|p^*\|+\|n_0^*\|+q_v\|v^*-v^0\|_{X_v})$; hence invertibility persists. The implicit function theorem (the analytic version, e.g., \cite{Zei86}) yields a local solution map. By the uniqueness in \Cref{thm:forward} and \Cref{lem:refsol} ii), it coincides with $S$. Differentiating $E(S(\cdot);\cdot)=0$, we obtain \eqref{eq:linsys}; this proves i) and ii). For iii), on $\Dbar$ we have $p^0=A\psi$ and $v^0_{tt}=W(A)_{tt}\in L^2(0,T)$, independent of $x$. Hence the right-hand side of \eqref{eq:linsys} at $(0,0)$ is bounded from $L^2(D)^2$ into $L^2(L^2)$.
\end{proof}

%=====================================================================
\section{Linearization and channel separation}\label{sec:lin}
%=====================================================================
Inserting Fourier series into \eqref{eq:model}, we obtain for every $m\in\ZZ$
\begin{equation}\label{eq:mh}
\begin{aligned}
\Lm\hat p_m&=-m^2\omega^2\Big[\eta\sum_k\hat p_k\hat p_{m-k}+c^2\rho_0n_0\hat v_m\Big]+\hat h_m,\\
d_m\hat v_m&=\sum_k\big[\zeta+\xi\big(2(\ii(m-k)\omega)^2+(\ii k\omega)(\ii(m-k)\omega)\big)\big]\hat v_k\hat v_{m-k}-\mu\hat p_m .
\end{aligned}
\end{equation}
At $(n_0^*,\eta^*)=(0,0)$ the terms $2\eta^*(p^*dp)_{tt}$ and $c^2\rho_0n_0^*dv_{tt}$ in \eqref{eq:linsys} vanish. Hence $dv$ does not enter the pressure equation. Let $(dn_0,d\eta)\in L^2(D)^2$, extended by zero, and set $g_1:=d\eta$, $g_2:=dn_0$. Since $p^0=A\psi$ and $v^0=W(A)$ on $\Dbar$, the linearized pressure harmonics for excitation $i=1,2$ satisfy
\begin{equation}\label{eq:linM}
\begin{aligned}
&\Lm\,d\hat p^{(i)}_m=-m^2\omega^2\sum_{k=1}^2(M_m)_{ik}g_k,\\
&\text{where}\quad M_m=\begin{pmatrix}A_1^2s_m&c^2\rho_0\widehat W_m(A_1)\\ A_2^2s_m&c^2\rho_0\widehat W_m(A_2)\end{pmatrix}.
\end{aligned}
\end{equation}
Dividing by $-(c^2+\ii m\omega b)$, we see that \eqref{eq:linM} is equivalent to $(-\Delta-\Psi(m))d\hat p^{(i)}_m=-\Psi(m)\sum_k(M_m)_{ik}g_k$.

\begin{lemma}[harmonic Helmholtz problems]\label{lem:Lm}
Let \Cref{ass:G} hold, let $m\in\ZZ$ and let $F\in(H^1(\Omega))^*$. Let
\[
a_m(u,\phi):=(c^2+\ii m\omega b)\big[(\nabla u,\nabla\phi)+\sigma_m(u,\phi)_{\partial\Omega}\big]-m^2\omega^2(u,\phi).
\]
Then the following hold:
\begin{thmlist}
\item The problem $a_m(u,\phi)=F(\phi)$ for all $\phi\in H^1(\Omega)$ has a unique solution $u\in H^1(\Omega)$.
\item The solution depends continuously on $F$.
\end{thmlist}
\end{lemma}
\begin{proof}
We first show injectivity. For $m=0$, $c^2(\|\nabla u\|^2+\gamma\|u\|^2_{\partial\Omega})=0$ gives $u=0$. For $m\neq0$, the imaginary part of $a_m(u,u)$ equals $m\omega[b\|\nabla u\|^2+(b\gamma+c^2\beta)\|u\|^2_{\partial\Omega}]$. Since $b>0$ and $\gamma>0$, we obtain $\nabla u=0$ and $u|_{\partial\Omega}=0$; hence $u=0$. Next, we write $a_m=a^0_m+k_m$, where $a^0_m(u,\phi):=(c^2+\ii m\omega b)(u,\phi)_{H^1(\Omega)}$ and $k_m:=a_m-a^0_m$. Then $|a^0_m(u,u)|\ge c^2\|u\|^2_{H^1}$, and $k_m$ is compact by Rellich's theorem and the compactness of the trace $H^1(\Omega)\to L^2(\partial\Omega)$. Therefore the Fredholm alternative yields i) and ii).
\end{proof}

\begin{definition}\label{def:K}
Let $\MM\subset\NN$. We define $K:L^2(D)^2\to\prod_{m\in\MM}L^2(\Sigma)^2$ by $K(dn_0,d\eta):=(\trS d\hat p^{(i)}_m)_{m\in\MM,\,i=1,2}$, where $d\hat p^{(i)}_m$ solves \eqref{eq:linM} in the sense of \Cref{lem:Lm}.
\end{definition}

\noindent For $m\ge1$ we have $\Psi(m)=m^2\omega^2(c^2-\ii m\omega b)/(c^4+m^2\omega^2b^2)$. Hence $\Real\Psi(m)>0$, $\Imag\Psi(m)<0$, and $|\Psi(m)|=m^2\omega^2(c^4+m^2\omega^2b^2)^{-1/2}$ is strictly increasing in $m$ and bounded by $m\omega/b$. Consequently, with $\tau_m:=\Psi(m)^{1/2}$ (principal root), the numbers $\pm\tau_m$, $m\in\NN$, are pairwise distinct and nonzero.

\begin{lemma}[invertibility of the modulation matrix]\label{lem:det}
Let \Cref{ass:G,ass:R} hold, let $m\in\NN$, and assume $s_m\neq0$ and $\hat\psi_m\neq0$. Let $H_j(x,y):=\sum_{l=0}^jx^ly^{j-l}$. Then the following hold:
\begin{thmlist}
\item $\det M_m=c^2\rho_0s_mA_1A_2(A_1-A_2)G_m(A_1,A_2)$, where
\begin{equation}\label{eq:Gm}
G_m(A_1,A_2)=\hat\chi_m-A_1A_2\sum_{k\ge3}\hat w_{k,m}H_{k-3}(A_1,A_2).
\end{equation}
The function $G_m$ is real analytic on $(-A^*,A^*)^2$, and $G_m(A_1,0)=\hat\chi_m\neq0$. The coefficient $\hat w_{2,m}$ does not contribute.
\item For every $A_1\in(-A^*,A^*)\setminus\{0\}$, the set $\{A_2:\det M_m=0\}$ consists of $0$, $A_1$ and a set without accumulation points in $(-A^*,A^*)$.
\item If $s_m\hat\psi_m\neq0$ for all $m\in\MM$, then for each $A_1\neq0$ the set of $A_2$ with $\det M_m=0$ for some $m\in\MM$ is countable, and the exceptional set in $(-A^*,A^*)^2$ has Lebesgue measure zero.
\item If $s_m=0$, then $\det M_m\equiv0$. If $\zeta=\xi=0$ and $\hat\psi_m=0$, then $\det M_m\equiv0$.
\item If $\zeta=\xi=0$, then $\det M_m=c^2\rho_0s_m\hat\chi_mA_1A_2(A_1-A_2)$.
\end{thmlist}
\end{lemma}

\begin{proof}
By \Cref{lem:bubble} iv), $\det M_m=c^2\rho_0s_m\sum_k\hat w_{k,m}(A_1^2A_2^k-A_2^2A_1^k)$. For $k=1$ the bracket is $A_1A_2(A_1-A_2)$. For $k=2$ it vanishes. For $k\ge3$ it equals $-A_1^2A_2^2(A_1-A_2)H_{k-3}(A_1,A_2)$. This gives \eqref{eq:Gm}. Let $\max_i|A_i|\le\rho'<\rho<A^*$. Then $|H_{k-3}|\le(k-2)\rho'^{k-3}$ and $|\hat w_{k,m}|\le T^{-1/2}B_k\le C\rho^{-k}$. Hence the double series converges absolutely, and $G_m$ is real analytic. At $A_2=0$ the factor $A_1A_2$ vanishes; hence $G_m(A_1,0)=\hat\chi_m$. Since $\hat\psi_m\neq0$ and $d_m\neq0$, this value is nonzero, which proves i). Since $G_m(A_1,\cdot)$ is real analytic on an interval and nonzero at $0$, its zeros are isolated; this gives ii). Since a countable union of countable sets is countable, the first part of iii) follows from ii). The exceptional set is Borel; hence Fubini's theorem gives measure zero. If $s_m=0$, the first column of $M_m$ vanishes. If $\zeta=\xi=0$ and $\hat\psi_m=0$, the second column equals $c^2\rho_0A_i\hat\chi_m=0$ by \Cref{lem:bubble} v). This proves iv), and v) follows from \Cref{lem:bubble} v).
\end{proof}

\begin{example}\label{ex:psi}
Let $\psi=e^{\varpi\cos\omega t}-I_0(\varpi)$ with $\varpi>0$, where $I_k$ are modified Bessel functions. Then $\hat\psi_0=0$ and $\hat\psi_k=I_{|k|}(\varpi)>0$ for $k\neq0$. Hence $s_m=\sum_{k\neq0,m}I_{|k|}(\varpi)I_{|m-k|}(\varpi)=I_m(2\varpi)-2I_0(\varpi)I_m(\varpi)>0$ for all $m\ge1$, since the term $k=-1$ is positive. Therefore $\MM=\NN$ is admissible in \Cref{lem:det} iii). The profile $e^{\varpi\cos\omega t}$ without subtraction, with $s_m=I_m(2\varpi)$, works as well.
\end{example}

%=====================================================================
\section{Linearized uniqueness}\label{sec:unique}
%=====================================================================
\begin{lemma}[unique continuation]\label{lem:uc}
Let \Cref{ass:G} hold, let $\Psi,\sigma\in\CC$, and let $g\in L^2(\Omega)$ with $g=0$ on $\Omega\setminus\Dbar$. Let $u\in H^1(\Omega)$ satisfy $\trS u=0$ and
\begin{equation}\label{eq:weakH}
(\nabla u,\nabla\phi)+\sigma(u,\phi)_{\partial\Omega}-\Psi(u,\phi)=-\Psi(g,\phi)\qquad\forall\phi\in H^1(\Omega).
\end{equation}
Then $u=0$ almost everywhere in $\Omega\setminus\Dbar$.
\end{lemma}

\begin{proof}
Choose $x_\Sigma\in\Sigma$ and a ball $B$ centred at $x_\Sigma$ with $B\cap\partial\Omega\subset\Sigma$ and $B\cap\Dbar=\emptyset$. Set $U:=(\Omega\setminus\Dbar)\cup B$. Since $\Omega\setminus\Dbar$ and $B$ are connected and $B\cap\Omega\neq\emptyset$, the open set $U$ is connected. Let $\tilde u=u$ on $\Omega\setminus\Dbar$ and $\tilde u=0$ on $B\setminus\Omega$. Since the trace of $u$ vanishes on $B\cap\partial\Omega$ and $\partial\Omega$ is Lipschitz, we have $\tilde u\in H^1_{\rm loc}(U)$. For $\phi\in C_c^\infty(U)$, the boundary term in \eqref{eq:weakH} vanishes because $\supp\phi\cap\partial\Omega\subset\Sigma$, and $(g,\phi)=0$ because $\supp\phi\cap\Dbar=\emptyset$. Hence $\Delta\tilde u+\Psi\tilde u=0$ in $\mathcal D'(U)$. Choose $k_\Psi\in\CC$ with $k_\Psi^2=\Psi$ and set $V(x,s):=\tilde u(x)e^{k_\Psi s}$ on $U\times\RR$. Since $\int e^{k_\Psi s}\partial_s^2\Phi\dd s=k_\Psi^2\int e^{k_\Psi s}\Phi\dd s$ and $\Delta\tilde u=-\Psi\tilde u$, we obtain $\langle V,(\Delta_x+\partial_s^2)\Phi\rangle=(k_\Psi^2-\Psi)\langle V,\Phi\rangle=0$ for all test functions $\Phi$. Thus $\Real V$ and $\Imag V$ are harmonic in the sense of distributions. Let $J_\varsigma$ be a radial mollifier with support in the ball of radius $\varsigma$. Then $V*J_\varsigma$ is smooth and harmonic and satisfies the mean value property; hence $V*J_\varsigma=V*J_\varsigma*J_{\varsigma'}$. Letting $\varsigma\to0$, we get $V=V*J_{\varsigma'}$ almost everywhere. Therefore $V$ is smooth and harmonic, hence real analytic \cite{Eva10}. Since $V=0$ on the nonempty open set $(B\setminus\overline\Omega)\times\RR$ and $U\times\RR$ is connected, we conclude $V\equiv0$, and $u=0$ on $\Omega\setminus\Dbar$.
\end{proof}

\begin{theorem}[linearized uniqueness]\label{thm:main}
Let \Cref{ass:G,ass:R} hold, let $A_1,A_2\in(-A^*,A^*)\setminus\{0\}$ with $A_1\neq A_2$, and let $\MM\subset\NN$ satisfy
\begin{equation}\label{eq:C}
\limsup_{R\to\infty}N_\MM(R)/\sqrt R=\infty .
\end{equation}
Assume that $\det M_m\neq0$ for all $m\in\MM$. Then the following hold:
\begin{thmlist}
\item $K$ is injective on $L^2(D)^2$.
\item Let $(dn_0,d\eta,dp^{(i)},dv^{(i)})$, $i=1,2$, solve \eqref{eq:linsys} at $n_0^*=\eta^*=0$, and let $\trS\widehat{dp^{(i)}}_m=0$ for $m\in\MM$. Then $dn_0=d\eta=0$, $dp^{(i)}=0$ and $dv^{(i)}=0$.
\item If $\zeta=\xi=0$ and $s_m\hat\psi_m\neq0$ on $\MM$, then i) and ii) hold for all nonzero $A_1\neq A_2$, without smallness of the amplitudes.
\item If $|A_i|\le A_T$, then $K$ is the continuous extension to $L^2(D)^2$ of the Fr\'echet derivative $F'(0,0)$, taken in the $L^\infty$ topology and restricted to the harmonics $m\in\MM$. This holds for $\beta>0$, and for $\beta=0$ through \Cref{thm:forward} ii).
\end{thmlist}
\end{theorem}
\noindent By \Cref{lem:det} iii), the assumption $\det M_m\neq0$ on $\MM$ holds for every $A_1\neq0$ and all $A_2$ outside a countable set whenever $s_m\hat\psi_m\neq0$ on $\MM$.

\begin{proof}
We first prove i). Let $K(dn_0,d\eta)=0$.\\
\noindent \emph{Step 1 (channel separation).} For $m\in\MM$ and $k=1,2$ set $dq^{(k)}_m:=\sum_i(M_m^{-1})_{ki}d\hat p^{(i)}_m$. The operator $\Lm$ and the boundary condition are the same for $i=1,2$. Hence $dq^{(k)}_m$ satisfies \eqref{eq:weakH} with $\Psi=\Psi(m)$, $\sigma=\sigma_m$ and $g=g_k$. Moreover, $\trS dq^{(k)}_m=0$.\\
\noindent \emph{Step 2.} By \Cref{lem:uc}, $dq^{(k)}_m=0$ on $\Omega\setminus\Dbar$.\\
\noindent \emph{Step 3.} Let $w$ be the extension of $dq^{(k)}_m$ by zero to $\RR^d$. Then $w\in L^2(\RR^d)$ vanishes outside $\Dbar$. We split a test function into a part supported in $\Omega$, where \eqref{eq:weakH} applies, and a part supported outside $\Dbar$, where $w=g_k=0$. Hence $(-\Delta-\Psi(m))w=-\Psi(m)g_k$ in $\mathcal D'(\RR^d)$. No $H^2$ regularity of $w$ is needed.\\
\noindent \emph{Step 4.} For $f\in L^2$ supported in $\Dbar$, the Fourier--Laplace transform $\mathcal Ff(z):=\int f(x)e^{-\ii z\cdot x}\dd x$ is entire on $\CC^d$, and $|\mathcal Ff(z)|\le\|f\|_{L^1}e^{R_D|\Imag z|}$. Transforming the equation of Step 3, we obtain $(z\cdot z-\Psi(m))\mathcal Fw(z)=-\Psi(m)\mathcal Fg_k(z)$ on $\RR^d$, and by the identity theorem on $\CC^d$. For $\theta\in S^{d-1}$ let $\Gamma(\tau):=\mathcal Fg_k(\tau\theta)$, $\tau\in\CC$. At $\tau=\pm\tau_m$ we have $z\cdot z=\Psi(m)\neq0$. Hence $\Gamma(\pm\tau_m)=0$ for all $m\in\MM$.\\
\noindent \emph{Step 5 (Jensen).} Suppose $\Gamma\not\equiv0$, and write $\Gamma=\tau^j\Gamma_0$ with $\Gamma_0(0)\neq0$. Let $n(r)$ be the number of zeros of $\Gamma_0$ in $|\tau|\le r$. The zeros $\pm\tau_m$ are distinct and nonzero, and $|\tau_m|\le(m\omega/b)^{1/2}$. Hence $n(r)\ge2N_\MM(br^2/\omega)$. On $|\tau|=er\ge1$ we have $|\Gamma_0|\le|\Gamma|\le\|g_k\|_{L^1}e^{R_Der}$. Jensen's formula \cite{Rud87} on the disc of radius $er$ therefore gives
\[
n(r)\le\int_r^{er}\frac{n(t)}t\dd t\le eR_Dr+\log\|g_k\|_{L^1}-\log|\Gamma_0(0)| .
\]
With $R=br^2/\omega$ and $C_2:=\frac12\big(\log\|g_k\|_{L^1}-\log|\Gamma_0(0)|\big)$, which does not depend on $R$, we obtain $N_\MM(R)\le\frac e2R_D\sqrt{\omega/b}\,\sqrt R+C_2$ for all $R\ge b/(e^2\omega)$. This contradicts \eqref{eq:C}. Consequently $\Gamma\equiv0$.\\
\noindent \emph{Step 6.} Since $\theta$ is arbitrary, $\mathcal Fg_k=0$ on $\RR^d$, and Plancherel's theorem gives $g_k=0$. Hence $d\eta=dn_0=0$, which proves i).

\noindent For ii), i) gives $dn_0=d\eta=0$. Then every harmonic of $dp^{(i)}$ solves the homogeneous form of \eqref{eq:linM}, and \Cref{lem:Lm}, applied for all $m\in\ZZ$, gives $dp^{(i)}=0$. Consequently $L_{v^0(x,\cdot)}dv^{(i)}(x,\cdot)=0$ for almost every $x$. Since $\|v^0(x,\cdot)\|_{H^2_\per}\le B(|A_i|)<1/(2\ell q)$, \Cref{lem:bubbleinv} gives $dv^{(i)}=0$.

\noindent For iii), \Cref{lem:det} v) gives $\det M_m\neq0$ for all nonzero $A_1\neq A_2$, and \Cref{lem:bubble} v) gives $A^*=\infty$ and $L_{v^0}=L_0$. Since Steps 1--6 are linear and use no smallness, i) and ii) follow.

\noindent Item iv) follows from \Cref{thm:frechet} and the derivation of \eqref{eq:linM}.
\end{proof}

\noindent The boundary parameter $\beta$ enters only through \Cref{lem:Lm}. The knowledge of $D$ is used twice: to make $v^0=W(A)$ independent of $x$ on $\Dbar$, and in Steps 2--4.

\begin{lemma}[counting condition]\label{lem:count}
Let $\MM\subset\NN$. Then the following hold:
\begin{thmlist}
\item If $\sum_{m\in\MM}1/m=\infty$, then \eqref{eq:C} holds.
\item The converse fails: $\MM=\{\lfloor k^{3/2}\rfloor:k\in\NN\}$ satisfies \eqref{eq:C}, while $\sum_{m\in\MM}1/m<\infty$.
\end{thmlist}
\end{lemma}
\begin{proof}
For i), assume $\sum_{m\in\MM}1/m=\infty$ and suppose, to the contrary, that $N_\MM(R)\le C\sqrt R$ for all $R\ge1$. Then Abel summation gives
\[
\sum_{m\in\MM,\,m\le X}\frac1m=\frac{N_\MM(X)}X+\int_1^X\frac{N_\MM(R)}{R^2}\dd R\le3C\qquad\text{for all }X\ge1 .
\]
Hence the series converges, which is a contradiction. For ii), $(k+1)^{3/2}-k^{3/2}\ge1$, so the elements are distinct. Moreover $N_\MM(R)\asymp R^{2/3}$; therefore \eqref{eq:C} holds, whereas $\sum_{m\in\MM}1/m\asymp\sum_kk^{-3/2}<\infty$.
\end{proof}

\noindent For $\MM=\{k^2\}$ condition \eqref{eq:C} fails. This is a limitation of the method; we do not know whether uniqueness holds in that case. A second route, through the Blaschke condition in the spectral variable, covers $\beta=0$ and observation sets inside $\Omega$. For $\Sigma\subset\partial\Omega$, \Cref{thm:main} is stronger: it allows $\beta\ge0$, and \eqref{eq:C} is weaker than $\sum1/m=\infty$ by \Cref{lem:count}. The value of the second route is that $\Sigma$ may lie inside $\Omega$.

\begin{proposition}[Blaschke route, $\beta=0$]\label{prop:blaschke}
Let \Cref{ass:G,ass:R} hold with $\beta=0$, let $\det M_m\neq0$ for $m\in\MM$, and let $\sum_{m\in\MM}1/m=\infty$. Let $(\lambda_j,\varphi_{j,l})$ be the eigenpairs of $\Aop$. Assume that one of the following holds:
\begin{thmlist}[label=\alph*)]
\item $\Sigma\subset\partial\Omega$ is relatively open;
\item $\Sigma\subset\overline\Omega$ is a set on which the trace from $\mathcal D(\Aop)$ is bounded, and, for every $j$, $\sum_lc_l\varphi_{j,l}=0$ on $\Sigma$ implies $c=0$ (a linear independence condition of the type used in \cite{KR23}).
\end{thmlist}
Then $K$ is injective.
\end{proposition}
\begin{proof}
Since $\beta=0$, we have $\sigma_m=\gamma$, and $\Aop$ is self-adjoint and positive with spectral projections $P_j$. Separating channels as in Step 1 of the proof of \Cref{thm:main}, we obtain, for one channel $g:=g_k$, $dq_m=-\Psi(m)(\Aop-\Psi(m))^{-1}g$, where $\Psi(m)\notin\sigma(\Aop)$ because $\Imag\Psi(m)<0$. Let $\mathcal G(\lambda):=\trS(\Aop-\lambda)^{-1}g$. Then $\mathcal G(\Psi(m))=0$ for $m\in\MM$. Let $s_0:=\sqrt2c^2/(\omega b)$ and $H:=\{\Real z>s_0\}$. With $w=c^2+\ii\omega bz$ we have $\Imag\Psi(z)=-\frac{\Imag w}{b^2}(1-c^4/|w|^2)\le-\omega\Real z/(2b)$ on $H$. The only pole of $\Psi$, $\ii c^2/(\omega b)$, lies outside $H$. Hence $\Phi:=\mathcal G\circ\Psi$ is analytic on $H$. Since $\|(\Aop-\lambda)^{-1}\|\le|\Imag\lambda|^{-1}$, and the trace is bounded on $\mathcal D(\Aop^{1/2})$ in case a) and on $\mathcal D(\Aop)\subset H^2(\Omega)$ in case b) \cite[Chapter~2]{Gri11}, we obtain $\|\Phi(z)\|\le C(1+|z|)^2$ on $H$. For fixed $y$, the function $\Upsilon_y(z):=\langle\Phi(z+s_0),y\rangle/(z+1)^2$ is bounded on the right half-plane and vanishes at $m-s_0$, $m\in\MM$. Since $\sum_{m\in\MM}(m-s_0)/(1+(m-s_0)^2)=\infty$, the Blaschke condition for the half-plane \cite{Gar07} gives $\Upsilon_y\equiv0$. Hence $\Phi\equiv0$. The set $\Psi(H)$ is open and contained in the connected set $\CC\setminus\sigma(\Aop)$; therefore $\mathcal G\equiv0$ there. The continuation is in the spectral variable $\lambda$, not in $1/m$. Let $\Gamma_j$ be a circle around $\lambda_j$ that encloses no other eigenvalue. The Riesz projection $P_j=-\frac1{2\pi\ii}\oint_{\Gamma_j}(\Aop-\lambda)^{-1}\dd\lambda$ converges in $\mathcal L(L^2,\mathcal D(\Aop))$, because $\Aop(\Aop-\lambda)^{-1}$ is bounded on $\Gamma_j$. Since $\trS$ is bounded on $\mathcal D(\Aop)$, it commutes with the integral, and therefore $\trS P_jg=-\frac1{2\pi\ii}\oint_{\Gamma_j}\mathcal G\dd\lambda=0$. In case b) the linear independence assumption gives $(g,\varphi_{j,l})=0$ for all $j,l$. In case a) the same conclusion follows from \Cref{lem:uc}, applied with $D$ replaced by an arbitrary small ball, together with analyticity of eigenfunctions. By completeness of the eigenfunctions, $g=0$. The states vanish as in the proof of \Cref{thm:main} ii).
\end{proof}

%=====================================================================
\section{Stability on finite-dimensional subspaces and noise amplification}\label{sec:stab}
%=====================================================================
\begin{theorem}[finite-dimensional stability]\label{thm:stab}
Let the assumptions of \Cref{thm:main} hold. Let $X_J\subset L^2(D)^2$ be finite-dimensional, and let $K_N$ denote $K$ restricted to the harmonics $m\le N$. Then the following hold:
\begin{thmlist}
\item There is $N_J$ such that $K_N$ is injective on $X_J$ for all $N\ge N_J$, and $\|\vartheta\|\le C_J\|K_N\vartheta\|$ for $\vartheta\in X_J$, with $C_J=1/\sigma_{\min}(K_N|_{X_J})$.
\item If, in addition, $X_J\subset L^\infty(D)^2$ and $|A_i|\le A_T$, then there is $r_J>0$ such that $\|\vartheta-\vartheta'\|\le2C_J\|F_N(\vartheta)-F_N(\vartheta')\|$ for all $\vartheta,\vartheta'\in X_J$ with $\|\vartheta\|,\|\vartheta'\|\le r_J$, where $F_N$ is the data map restricted to $m\le N$.
\end{thmlist}
\end{theorem}
\begin{proof}
For i), the subspaces $\ker K_N\cap X_J$ decrease in $N$. Hence their dimensions are eventually constant. Their intersection equals $\ker K\cap X_J=\{0\}$ by \Cref{thm:main}. Therefore $\ker K_N\cap X_J=\{0\}$ for large $N$, and the bound follows since $X_J$ is finite-dimensional. For ii), all norms on $X_J$ are equivalent, and $F_N$ is $C^1$ with $F_N'(0)=K_N$ by \Cref{thm:frechet}. Choose $r_J$ with $\|F_N'(\vartheta)-K_N\|\le1/(2C_J)$ on the ball of radius $r_J$. Then the mean value theorem gives $\|K_N(\vartheta-\vartheta')\|\le\|F_N(\vartheta)-F_N(\vartheta')\|+\|\vartheta-\vartheta'\|/(2C_J)$. Combining this with i), we obtain ii).
\end{proof}

\noindent We make no claim on stability in infinite dimensions. Next we quantify the channel separation at one harmonic.

\begin{proposition}[noise amplification]\label{prop:noise}
Let $\zeta=\xi=0$, let $A_1\neq A_2$ be nonzero, and assume $s_m\hat\psi_m\neq0$. Let $e^{(i)}$ be the error in $\trS d\hat p^{(i)}_m$, and let $e_k:=\sum_i(M_m^{-1})_{ki}e^{(i)}$, where $k=1$ is the $\eta$ channel and $k=2$ the $n_0$ channel. Then the following hold:
\begin{thmlist}
\item $\|e_k\|\le\rho_k(\|e^{(1)}\|^2+\|e^{(2)}\|^2)^{1/2}$, with equality attainable, where
\begin{equation}\label{eq:rho}
\rho_2=\frac{(A_1^4+A_2^4)^{1/2}}{c^2\rho_0|A_1A_2(A_1-A_2)|\,|\hat\chi_m|}\qquad\text{and}\qquad
\rho_1=\frac{(A_1^2+A_2^2)^{1/2}}{|s_m|\,|A_1A_2(A_1-A_2)|}.
\end{equation}
\item $|\hat\chi_m|=\mu|\hat\psi_m|f(m\omega)^{-1/2}$ with $f(x):=(\omega_0^2-x^2)^2+\delta^2\omega_0^2x^2$, $x>0$. For fixed $|\hat\psi_m|$, the factor $\mu f(m\omega)^{-1/2}$ has the following properties:
 \begin{thmlist}
 \item if $\delta<\sqrt2$, it is maximal at $m\omega=\omega_0(1-\delta^2/2)^{1/2}$, with maximum $\mu/(\delta\omega_0^2(1-\delta^2/4)^{1/2})$;
 \item if $\delta\ge\sqrt2$, it is strictly decreasing in $m\omega$.
 \end{thmlist}
\item (Absolute noise.) If $\|e^{(i)}\|\le\varepsilon$ and $A_2=\alpha A_1$, then the $n_0$-channel error is at most $\sqrt2\rho_2\varepsilon$ with $\rho_2\propto1/A_1$, and the $\eta$-channel error is at most $\sqrt2\rho_1\varepsilon$ with $\rho_1\propto1/A_1^2$.
\item (Relative noise.) If $\|e^{(i)}\|\le\varepsilon\|y^{(i)}\|$ with $y^{(i)}:=\trS d\hat p^{(i)}_m$, then
\[
\|e_k\|\le\sqrt2\rho_k\varepsilon C_m\big(\max_iA_i^2|s_m|\|d\eta\|+\max_i|A_i|c^2\rho_0|\hat\chi_m|\|dn_0\|\big),
\]
 where $C_m:=m^2\omega^2\|\trS\Lm^{-1}\|$. For $A_2=\alpha A_1$, the two terms of this bound scale as follows:
 \begin{thmlist}
 \item in the $n_0$ channel, the term with $dn_0$ is independent of $A_1$, and the term with $d\eta$ is proportional to $A_1$;
 \item in the $\eta$ channel, the term with $d\eta$ is independent of $A_1$, and the term with $dn_0$ is proportional to $1/A_1$.
 \end{thmlist}
\end{thmlist}
\end{proposition}
\begin{proof}
From Cramer's rule and \Cref{lem:det} v) we obtain
\[
M_m^{-1}=\frac1{\det M_m}\begin{pmatrix}c^2\rho_0A_2\hat\chi_m&-c^2\rho_0A_1\hat\chi_m\\-A_2^2s_m&A_1^2s_m\end{pmatrix}.
\]
Hence $\rho_k$ is the Euclidean norm of row $k$, and the Cauchy--Schwarz inequality, applied pointwise, gives i). For ii), set $u=x^2$. Then $\mathrm df/\mathrm du=2(u-\omega_0^2)+\delta^2\omega_0^2$, and $f$ is convex in $u$. The critical point $u=\omega_0^2(1-\delta^2/2)$ is positive if and only if $\delta<\sqrt2$, and there $f=\delta^2\omega_0^4(1-\delta^2/4)$. If $\delta\ge\sqrt2$, then $f$ is increasing in $u>0$. Inserting $A_2=\alpha A_1$ into \eqref{eq:rho}, we obtain iii). For iv), \eqref{eq:linM} gives $\|y^{(i)}\|\le C_m(A_i^2|s_m|\|d\eta\|+|A_i|c^2\rho_0|\hat\chi_m|\|dn_0\|)$. Combining this with i) and iii), we obtain iv).
\end{proof}

\noindent Item iii) shows that, under absolute noise, both channels deteriorate as $A_1\to0$, whereas large amplitudes are limited by $A^*$ and by the linearization error.

%=====================================================================
\section{All-at-once frozen Newton method}\label{sec:newton}
%=====================================================================
We follow the all-at-once framework of \cite{KR23,RK26} and the frozen Newton method of \cite[Section~2.2.1]{K23}. Fix $N\in\NN$. We use the model truncated to harmonics $|m|\le N$ and lift the parameters harmonicwise, $x=((\eta_m,n_m)_{m\le N};(p^{(i)},v^{(i)})_{i=1,2})$; the states take values in $H^2(\Omega;\CC)$. The model operator $\Ff$ has three blocks. For $i=1,2$ and $1\le m\le N$, the pressure block is $\Lm\hat p^{(i)}_m+m^2\omega^2b^{(i)}_m-\hat h^{(i)}_m$, where
\[
b^{(i)}_m:=\eta_m\widehat{(p^{(i)}p^{(i)})}_m+c^2\rho_0n_m\hat v^{(i)}_m .
\]
The ODE block is $L_0v^{(i)}-\Proj_NQ(v^{(i)},v^{(i)})+\mu p^{(i)}$, and the observation block is $\trS\hat p^{(i)}_m$. The reference point is $x^0$ with $p^{0,(i)}=A_i\varphi\Proj_N\psi$ and $v^{0,(i)}=W_N(A_i\varphi)$, the periodic solution of the truncated bubble ODE; accordingly, $M^N_m$ is formed with $s^N_m$ and $\widehat W^N_m$. Let $K:=\Ff'(x^0)$ and $L^N_{v^0}:=L_0-2\Proj_NQ(v^0,\cdot)$. Let $C_\varphi:=1+\|\varphi\|_{W^{2,\infty}}+\|\nabla\varphi\|_\infty^2$; then $\|\varphi^k\|_{W^{2,\infty}}\le k^2C_\varphi$. Hence, for $|A|<A^*$, we obtain
\begin{equation}\label{eq:Theta}
\|v^0\|_{W^{2,\infty}(H^2_\per)}\le C_\varphi\sum_kk^2B_k|A|^k=:\Theta_\varphi(|A|).
\end{equation}

\begin{assumption}[amplitudes for the truncated model]\label{ass:T}
The amplitudes satisfy $2\ell qC_{\rm alg}\Theta_\varphi(|A_i|)<1$, $i=1,2$, where $C_{\rm alg}$ is the norm of multiplication $W^{2,\infty}(\Omega)\times H^2(\Omega)\to H^2(\Omega)$.
\end{assumption}

\noindent By \eqref{eq:Theta} and a Neumann series, \Cref{ass:T} makes $L^N_{v^0}$ invertible on states with values in $H^2(\Omega)$. This condition is stronger than $|A_i\varphi|<A^*$.

\begin{proposition}[range invariance]\label{prop:ri}
Let \Cref{ass:T} hold and let $\det M^N_m\neq0$ for $1\le m\le N$. For a state $x$ let $e^{(i)}:=v^{(i)}-v^{0,(i)}$, and let $r(x)=((r_{\eta,m},r_{n,m})_{m\le N};(r_p^{(i)},r_v^{(i)})_{i=1,2})$ be defined by
\[
\begin{gathered}
r_p^{(i)}:=p^{(i)}-p^{0,(i)},\qquad r_v^{(i)}:=e^{(i)}-(L^N_{v^0})^{-1}\Proj_NQ(e^{(i)},e^{(i)}),\\
\begin{pmatrix}r_{\eta,m}\\r_{n,m}\end{pmatrix}:=(M^N_m)^{-1}\begin{pmatrix}b^{(1)}_m\\b^{(2)}_m\end{pmatrix}.
\end{gathered}
\]
Then $\Ff(x)-\Ff(x^0)=K\,r(x)$ for every $x$.
\end{proposition}
\begin{proof}
In the pressure block, $K$ acts on the parameters through the term $m^2\omega^2M^N_m(r_{\eta,m},r_{n,m})^\top$. Hence both sides equal $\Lm(\hat p^{(i)}_m-\hat p^{0,(i)}_m)+m^2\omega^2b^{(i)}_m$. In the ODE block, the identity $Q(v,v)-Q(v^0,v^0)=2Q(v^0,e)+Q(e,e)$ gives $L_0e-\Proj_N[Q(v,v)-Q(v^0,v^0)]+\mu r_p=L^N_{v^0}r_v+\mu r_p$. The observation block is linear.
\end{proof}

\noindent Thus the quadratic bubble terms are absorbed into $r_v$, and the pressure residual is solved by $(M^N_m)^{-1}$; in particular, no lower bound on the reference state, as in \cite{RK26}, is needed. Let $\check X$ be the space of parameters that are constant in $m$ and lie in $X_J$, together with all states. We assume
\begin{equation}\label{eq:UN}
\nsp K\cap\check X=\{0\}.
\end{equation}
We briefly explain why \eqref{eq:UN} is expected for large $N$. The linear pressure part of the truncated model is not truncated, since $\Lm$ is exact; only $M^N_m$ changes, and $M^N_m\to M_m$ as $N\to\infty$. By \Cref{thm:stab}, injectivity on $X_J$ is an open condition.

\begin{lemma}[choice of the penalty operator]\label{lem:P}
Let \Cref{ass:T} hold, assume \eqref{eq:UN}, and let $\mathcal Z:=\nsp K$. Then the following hold:
\begin{thmlist}
\item $\mathcal Z+\check X$ is closed and the sum is direct.
\item There is an equivalent inner product $\langle\cdot,\cdot\rangle'$ with $\check X\perp'\mathcal Z$.
\item With $P$ the $\langle\cdot,\cdot\rangle'$-orthogonal projection onto $\mathcal Z$, we have $\nsp(K)^{\perp'}=\nsp P$, $Px=0$ for all $x\in\check X$, and $\nsp K\cap\nsp P=\{0\}$.
\end{thmlist}
\end{lemma}
\begin{proof}
By \Cref{lem:Lm} and \Cref{ass:T}, the kernel of $K$ is a graph over its parameter part: $\mathcal Z=\{(g,\mathcal Sg):g\in\mathcal G\}$ with $\mathcal G$ closed. Hence $\mathcal Z+\check X$ is the sum of a closed subspace and a finite-dimensional parameter space times the full state space. Therefore it is closed, and it is direct by \eqref{eq:UN}. Set $\mathcal C:=\check X\oplus(\mathcal Z\oplus\check X)^\perp$. Then $X=\mathcal Z\oplus\mathcal C$, and the oblique projection $\Pi$ onto $\mathcal Z$ along $\mathcal C$ is bounded. Define $\langle u,w\rangle':=\langle\Pi u,\Pi w\rangle+\langle(I-\Pi)u,(I-\Pi)w\rangle$. Then $P=\Pi$, $\nsp P=\mathcal C\supseteq\check X$, and $\mathcal Z\cap\mathcal C=\{0\}$. This proves i)--iii).
\end{proof}

\begin{proposition}[convergence of the frozen Newton method]\label{prop:newton}
Let \Cref{ass:G,ass:R,ass:T} hold with $\beta,\gamma>0$, let $N\in\NN$, let $\det M^N_m\neq0$ for $m\le N$, and let \eqref{eq:UN} hold. Let $x^\dagger$ be the exact solution, with parameters in $X_J$ that are constant in $m$, let $P$ be as in \Cref{lem:P}, and let $x^0\in B_\varrho(x^\dagger)$ with $\varrho>0$ sufficiently small. Assume, in addition, that $r$ from \Cref{prop:ri} satisfies the condition \cite[eq.~(2.10)]{K23} in the norm of $\langle\cdot,\cdot\rangle'$ on $B_\varrho(x^\dagger)$, that is, $\|(r(x^\dagger)-r(x))-(x^\dagger-x)\|'\le c\|x^\dagger-x\|'$ with some $c\in(0,1)$. Then the following hold:
\begin{thmlist}
\item The iterates of the frozen Newton method \cite[eq.~(2.9)]{K23} with $(K,P,\langle\cdot,\cdot\rangle')$ are well defined and remain in $B_\varrho(x^\dagger)$.
\item With the stopping index of \cite[eq.~(2.15)]{K23}, the iterates converge to $x^\dagger$ as the noise level tends to zero, and for exact data they converge as $n\to\infty$.
\end{thmlist}
\end{proposition}
\begin{proof}
By \Cref{prop:ri}, $\Ff$ satisfies the range invariance relation $\Ff(x)-\Ff(x^0)=Kr(x)$ used in \cite[Theorem~2.6]{K23}. Every component of $r$ is a continuous polynomial in $x$ composed with the fixed bounded operators $(M^N_m)^{-1}$ and $(L^N_{v^0})^{-1}$; hence $r$ is G\^ateaux differentiable. \Cref{lem:P} iii) gives condition (a) of \cite[eq.~(2.13)]{K23} and $Px^\dagger=0$, hence $P^*Px^\dagger=0$. Since $\nsp K\cap\nsp P=\{0\}$, the condition $x^0-x^\dagger\in(\nsp K\cap\nsp P)^{\perp'}$ holds trivially. Together with the assumed condition \cite[eq.~(2.10)]{K23}, all hypotheses of \cite[Theorem~2.6]{K23} hold in the Hilbert space $(X,\langle\cdot,\cdot\rangle')$. Consequently, i) and ii) follow from that theorem.
\end{proof}

\noindent The smallness condition \cite[eq.~(2.10)]{K23} is an assumption of \Cref{prop:newton}; we only indicate why it is expected for small $\varrho$, without a complete proof. By \Cref{prop:ri}, $r(x)-(x-x^0)$ contains no constant and no linear term in $x-x^0$. Indeed, at the reference states $b^{(i)}_m=[M^N_m(\eta_m,n_m)^\top]_i$ on $D$; hence the parameter components of $r$ differ from $(\eta_m,n_m)$ only by $(M^N_m)^{-1}$ applied to products of parameters with state increments, and the state components differ only by $-(L^N_{v^0})^{-1}\Proj_NQ(e,e)$. The size of the nonlinear part is controlled by a constant $C_N\lesssim\max_{m\le N}\|(M^N_m)^{-1}\|(1+\|p^0\|)+\|(L^N_{v^0})^{-1}\|q$. Consequently the condition is expected with $c\approx2C_N\varrho<1$ for small $\varrho$. It must be verified in the norm of $\langle\cdot,\cdot\rangle'$; since this norm is equivalent, only the constant changes. A complete estimate is not written out here. Since $C_N\ge\rho_2(N)$ and $\rho_2$ is unbounded in $m$, the case $N=\infty$ remains open. The reduced iteration used in \Cref{sec:num} ($P=0$) is not covered by \Cref{prop:newton}.

%=====================================================================
\section{Numerical experiments}\label{sec:num}
%=====================================================================
\subsection{Setting}
We nondimensionalize as in \cite{NR25}, with length $L=2$~mm and pressure $p_{\rm ref}=10^4$~Pa, which is well below $\kappa P_0=1.4\times10^5$~Pa. We take $R_0=2\,\mu$m, $\kappa=1.4$, $\rho_0=1000$~kg/m$^3$, $c=1500$~m/s and $b=10^{-3}$~m$^2$/s from \cite[Table~1]{NR25} (where the unit of $b$ is omitted in \cite[Table~1]{NR25}). As in \cite{NR25}, $\beta=1/c$ and $\gamma=1$. The bubble parameters of \cite[Table~1]{NR25} use $P_0=100$~Pa; they give $\delta=27.47$, so the bubble response has no resonance peak. We therefore use the ambient pressure $P_0=10^5$~Pa of \cite{NR24}, which gives $\omega_0=1.0247\times10^7$~rad/s ($f_0=1.631$~MHz). With the kinematic viscosity $\nu=8.9\times10^{-6}$~m$^2$/s of \cite[Table~1]{NR25} we obtain $\delta=0.8686$; we write $\delta=0.87$ below. As a low-damping case we also use the kinematic viscosity $\nu=10^{-6}$~m$^2$/s, which gives $\delta=0.0976$; we write $\delta=0.098$ below. The domain is $\Omega=(0,1)^2$ with $D=[0.25,0.75]^2$, and $\Sigma$ is one edge with $64$ receivers. The temporal profile is $\psi=(e^{2\cos\omega t}-I_0(2))/(e^2-I_0(2))$, that is, \Cref{ex:psi} with $\varpi=2$, normalized so that $\max\psi=1$. The amplitudes are $(A_1,A_2)=(0.4,0.2)$, where an amplitude $1$ corresponds to $10^4$~Pa. The density channel uses $\tilde n_{\max}=0.1$, which corresponds to $n_0\approx1.3\times10^{10}$~m$^{-3}$. The nonlinearity channel uses $\tilde\eta_{\max}=0.05$; this is about $3000$ times the physical value $\beta_ap_{\rm ref}/(\rho_0c^2)=1.56\times10^{-5}$, chosen so that this channel is visible in the data. Here $\beta_a=3.5$ \cite[Table~1]{NR25} denotes the acoustic nonlinearity parameter of the tissue, so that $\eta=\beta_a/(\rho_0c^2)$ \cite{NR25}; it is not the boundary parameter $\beta$ of \eqref{eq:model}. In nondimensional form, $\tilde\omega_0=13.6626$, $\tilde b=3.333\times10^{-4}$, $\tilde\gamma=2\times10^{-3}$, $\tilde\beta=1$, $\tilde\zeta=224.0$, $\tilde\xi=1/6$ and $\tilde\mu=13.333$; the unknowns are $\tilde\eta=\eta p_{\rm ref}$ and $\tilde n=\rho_0c^2v_0n_0/p_{\rm ref}$, with $v_0$ the equilibrium bubble volume. Each harmonic is discretized by five-point finite differences with second-order ghost-point Robin conditions and solved by a sparse LU factorization. With the forward problem truncated to the harmonics $|m|\le N$, the ODE is solved by harmonic balance on $4N+4$ equispaced time points, and the nonlinear forward problem by fixed-point iteration as in \cite{NR25} ($7$--$10$ sweeps to $10^{-11}$). The designed source is $h=\Lm(A\varphi\hat\psi_m)$ at the discrete level; hence $p^0=A\varphi\psi$ holds exactly on the grid. The profile $\varphi=s(x)s(y)$ uses a smooth $s$ equal to $1$ on $[0.25,0.75]$ and $0$ outside $[0.1,0.9]$, and the receivers sit at $x=(2j+1)/128$ on $\Sigma=\{y=0\}$. Pixels are $L^2$-normalized indicator functions.

\subsection{E1: solver verification}
\Cref{tab:E1} reports a manufactured-solution test for the full nonlinear system in two dimensions; the observed order is two. A one-dimensional closed-form test with Robin conditions also gives order two; for $m=3$ the $128$-point grid still has a phase error of $5.8\%$ (pollution). Each additional harmonic reduces the truncation error of the data by about a factor of ten. The harmonic balance solution of the ODE agrees with time integration to $6.8\times10^{-12}$ ($\delta=0.87$) and $4.0\times10^{-10}$ ($\delta=0.098$).

\begin{table}[H]
\footnotesize
\caption{E1: relative $L^2$ error of a manufactured solution of the full nonlinear system.}\label{tab:E1}
\begin{center}
\begin{tabular}{lcccc}\toprule
grid $n$ & 32 & 64 & 128 & 256\\\midrule
error & $5.45\times10^{-2}$ & $1.29\times10^{-2}$ & $3.19\times10^{-3}$ & $7.93\times10^{-4}$\\
order & -- & 2.08 & 2.02 & 2.01\\\bottomrule
\end{tabular}
\end{center}
\end{table}

\subsection{E2: resonance and noise amplification}
\begin{figure}[H]
\centering
\includegraphics[width=\textwidth]{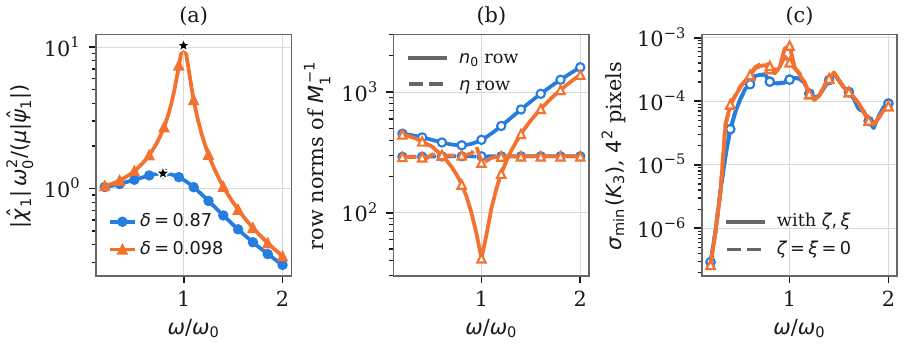}
\caption{E2. (a) Normalized bubble susceptibility $|\hat\chi_1|\omega_0^2/(\mu|\hat\psi_1|)$; stars mark the peak predicted by \Cref{prop:noise} ii). (b) Row norms of $M_1^{-1}$ (solid: $n_0$ row $\rho_2$; dashed: $\eta$ row $\rho_1$). (c) $\sigma_{\min}(K_3)$ on $4^2$ pixels (solid: with $\zeta,\xi$; dashed: $\zeta=\xi=0$). Blue with circles: $\delta=0.87$; orange with triangles: $\delta=0.098$.}\label{fig:E2}
\end{figure}

\Cref{fig:E2} scans $\omega/\omega_0\in[0.2,2]$ with $N=3$. Panel (a) shows $|\hat\chi_1|$. Its peak location and height agree with \Cref{prop:noise} ii) to four significant digits: the peak is at $\omega/\omega_0=0.7892$ with ratio $1.278$ to the static value for $\delta=0.87$, and at $0.9976$ with ratio $10.26$ for $\delta=0.098$. Panel (b) shows the row norms of $M_1^{-1}$. At $\omega=\omega_0$ we find $\rho_2=402.6$ for $\delta=0.87$, with or without $\zeta,\xi$. For $\delta=0.098$ we find $\rho_2=41.9$ with $\zeta,\xi$ and $45.2$ from \eqref{eq:rho}, a difference of $7.4\%$. At $2\omega_0$ the values are $1607$ and $1394$. Hence, for $\delta=0.098$, resonance reduces $\rho_2$ by about a factor of ten, while for $\delta=0.87$ the gain is only $1.28$. Panel (c) shows $\sigma_{\min}(K_3)$ on $4^2$ pixels per unknown. At $\omega_0$ it equals $2.2\times10^{-4}$ ($\delta=0.87$) and $7.5\times10^{-4}$ ($\delta=0.098$) with $\zeta,\xi$, and $2.2\times10^{-4}$ and $4.1\times10^{-4}$ without them; at $2\omega_0$ it equals $9.2\times10^{-5}$ and $8.4\times10^{-5}$. These values carry a discretization uncertainty of $2$--$3\%$. On $16^2$ pixels $\sigma_{\min}$ is below machine precision; the numerical rank then ranges from $54$ to $139$ as $\omega/\omega_0$ goes from $0.5$ to $2$.

\subsection{E3: dependence on the amplitudes}
\begin{figure}[H]
\centering
\includegraphics[width=\textwidth]{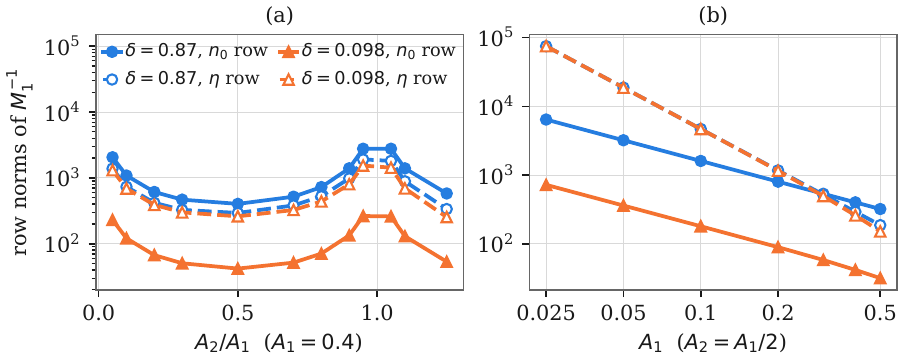}
\caption{E3. Row norms of $M_1^{-1}$ at $\omega=\omega_0$. (a) As functions of $A_2/A_1$ with $A_1=0.4$. (b) As functions of $A_1$ with $A_2=A_1/2$. Solid lines and filled markers: $n_0$ row; dashed lines and open markers: $\eta$ row. Blue with circles: $\delta=0.87$; orange with triangles: $\delta=0.098$.}\label{fig:E3}
\end{figure}

\Cref{fig:E3}(a) varies $A_2/A_1$ with $A_1=0.4$. Both $\rho_1$ and $\rho_2$ are smallest for $A_2/A_1\approx0.45$--$0.5$ and blow up as $A_2/A_1\to1$. Panel (b) uses $A_2=A_1/2$ and confirms \Cref{prop:noise} iii): for $\delta=0.87$ and $\zeta=\xi=0$, $\rho_2$ grows from $322$ to $6442$ and $\rho_1$ from $188$ to $75177$ as $A_1$ decreases from $0.5$ to $0.025$. These values of $\rho_1$ use $s_1$ computed from the truncated profile $\Proj_3\psi$; with the exact $s_1$ they are $186.2$ and $74499$. On $4^2$ pixels a single excitation with three harmonics already separates the channels ($\sigma_{\min}=1.9\times10^{-4}$). On $8^2$ pixels, however, a single excitation is singular ($\sigma_{\min}=2\times10^{-17}$), whereas two amplitudes give $3\times10^{-9}$. Hence the second amplitude of \Cref{lem:det} matters when $X_J$ is large. Finally, $|G_m/\hat\chi_m-1|$ scales like $A_1A_2$, in line with the vanishing contribution of $\hat w_{2,m}$ in \Cref{lem:det} i). We also varied the harmonic set and the observation set ($4^2$ pixels, $\omega=\omega_0$, with $\zeta,\xi$). Dropping the even harmonics reduces $\sigma_{\min}$ by factors $6$--$20$; for $\delta=0.098$ and one edge, $\{1,3\}$ gives $3.85\times10^{-5}$ and $\{1,2,3\}$ gives $7.66\times10^{-4}$. Here $M_m$ is computed with five harmonics; hence the last value differs slightly from the value $7.5\times10^{-4}$ of E2. Four edges increase $\sigma_{\min}$ by factors $4$--$10$. These finite-harmonic trends are only an illustration; condition \eqref{eq:C} is qualitative.

\subsection{E4: reconstruction}
\begin{figure}[H]
\centering
\includegraphics[width=\textwidth]{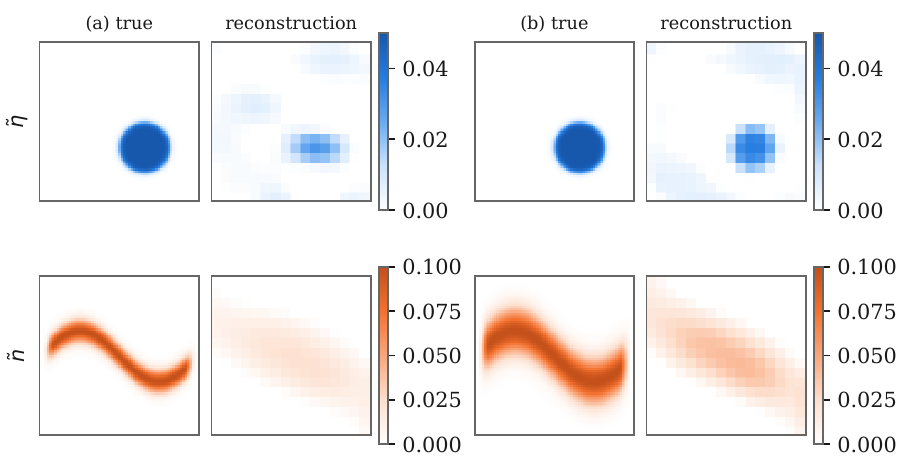}
\caption{E4 on $D=[0.25,0.75]^2$, $\delta=0.098$, $\omega=\omega_0$, $1\%$ noise, seed $0$. Top: $\tilde\eta$; bottom: $\tilde n$. (a) Narrow vessel, one edge, $m\le3$; errors $0.81$ ($\eta$) and $0.87$ ($n$). (b) Wide vessel, four edges, $m\le5$; errors $0.69$ ($\eta$) and $0.79$ ($n$).}\label{fig:E4}
\end{figure}

We use the reduced frozen Newton iteration \cite[eq.~(2.9)]{K23} with $P=0$, the operator $K$ frozen at $(0,0)$, $16^2$ pixels per unknown and $\alpha_n=\sigma_{\max}^2\,0.8^n$. The phantom consists of a sinusoidal vessel for $n$ and a disc-shaped inclusion for $\eta$, which overlap partly. To avoid an inverse crime, data are generated on a $256^2$ grid with $N+2$ harmonics, the full nonlinear model and smooth phantoms, while the inversion uses a $128^2$ grid with $N$ harmonics. The model error therefore matters. Let $y^\varepsilon$ be the data with relative noise level $\varepsilon$ and let $x_n$ be the iterates. We stop at the first $n$ with $\|y^\varepsilon-F(x_n)\|\le1.5(\varepsilon+\varepsilon_{\rm bp})\|y\|$, where $\varepsilon_{\rm bp}\|y\|$ is the residual at the best pixel approximation of the phantom; this quantity is available only in simulations. \Cref{tab:E4} lists results over five noise seeds for $\delta=0.098$ and $\omega=\omega_0$, and \Cref{fig:E4} shows one run for each configuration.

\begin{table}[H]
\footnotesize
\caption{E4: relative reconstruction errors at the stopping index (mean over five seeds; standard deviations are at most $0.003$). ``Oracle'' is the smallest error along the iteration (mean $\pm$ standard deviation). Best pixel approximation: $\eta$ $0.226$; $n$ $0.295$ (narrow) and $0.177$ (wide).}\label{tab:E4}
\begin{center}
\setlength{\tabcolsep}{3.5pt}\begin{tabular}{lcccccc}\toprule
configuration & noise & $\varepsilon_{\rm bp}$ & stop & error $\eta$ & error $n$ & oracle $\eta$ / $n$\\\midrule
narrow, one edge, $m\le3$ & 1\% & 2.3\% & 18 & 0.813 & 0.869 & $0.519\pm0.012$ / $0.734\pm0.002$\\
narrow, one edge, $m\le3$ & 5\% & & 14 & 0.829 & 0.872 & $0.643\pm0.027$ / $0.786\pm0.012$\\
wide, four edges, $m\le5$ & 1\% & 1.7\% & 20 & 0.689 & 0.785 & $0.684\pm0.001$ / $0.677\pm0.001$\\
wide, four edges, $m\le5$ & 5\% & & 15 & 0.732 & 0.791 & $0.686\pm0.007$ / $0.682\pm0.006$\\\bottomrule
\end{tabular}
\end{center}
\end{table}

\noindent E4 is a qualitative illustration. The $\eta$ inclusion is located, but the density channel is reconstructed only coarsely, with errors near $0.8$. Two causes are visible. First, the pixel representation dominates the model error. At $\omega_0$ the model error is $1.7$--$2.3\%$, against $0.5$--$0.8\%$ for a nodal phantom, and at $2\omega_0$ it is about $10\%$. Second, even the oracle error of $n$ stays at $0.68$--$0.79$, because the resolution of the density channel is limited by the resonant wavelength.

\subsection{E4b: resonance at equal wavelength}
To separate resonance from wavelength effects, we fix $\omega$ and move $\omega_0$ through $R_0\in\{2,4,0.4\}\,\mu$m, keeping $\delta=0.098$. \Cref{tab:samelam} shows that resonance strengthens the scattered field by a factor of about eight and reduces $\rho_2$ by factors $11$--$33$. Therefore it helps under absolute noise. Under relative noise, however, the reconstruction of $n$ is not better than below resonance, because at resonance the sensitivity concentrates in $m=1$. We therefore state the benefit of resonance only through $\rho_2$ and the signal-to-noise ratio.

\begin{table}[H]
\footnotesize
\caption{E4b: resonant and nonresonant excitation at the same wavelength (wide vessel, one edge, $m\le3$, $1\%$ noise, five seeds). $\|y\|$ is the norm of the data for the phantom; the errors of $n$ are means at the stopping index and along the iteration (oracle).}\label{tab:samelam}
\begin{center}
\begin{tabular}{lccccc}\toprule
 & $\|y\|$ & $\rho_2$ ($m=1$) & $\sigma_{\min}$ ($4^2$ px) & error $n$ & oracle $n$\\\midrule
resonant ($\omega=\omega_0$) & $3.7\times10^{-3}$ & 42 & $7.5\times10^{-4}$ & 0.798 & 0.687\\
above ($\omega=2\omega_0$) & $4.9\times10^{-4}$ & 1394 & $5.4\times10^{-5}$ & 1.416 & 0.842\\
below ($\omega=0.2\omega_0$) & $4.4\times10^{-4}$ & 445 & $4.9\times10^{-4}$ & 0.790 & 0.642\\\bottomrule
\end{tabular}
\end{center}
\end{table}

%=====================================================================
\section{Conclusion and open questions}\label{sec:concl}
%=====================================================================
We have shown that two excitations of different amplitudes separate the microbubble density from the tissue nonlinearity at every harmonic of the Westervelt--bubble system. Strong damping then turns any set of harmonics with $N_\MM(R)/\sqrt R$ unbounded into a linearized uniqueness result for every $\beta\ge0$. The analysis keeps the nonlinear bubble ODE exactly, at the price of a known region of interest. Several questions remain open. First, it is not known whether uniqueness holds when \eqref{eq:C} fails, for instance for $\MM=\{k^2\}$. Without strong damping ($b=0$) we have $\tau_m=m\omega/c$, the zero count grows only linearly, and our argument does not apply. Second, convergence of the frozen Newton method with infinitely many harmonics is open, since $\|M_m^{-1}\|$ is not uniformly bounded. Third, we do not know how to remove the assumption that $D$ is known while keeping $\zeta,\xi\neq0$. Fourth, the JMGT version of the bubble system and a positive background bubble density, which makes the medium dispersive, are not covered. Finally, the numerical experiments indicate that the resolution of the density channel is limited by the resonant wavelength; a quantitative explanation is open.

%\ack{Not Applicable.}

%\funding{\textbf{[to be completed by the authors]}}
% List of funder names and grant numbers.

%\roles{\textbf{[to be completed by the authors]}}
% Author names and contributions, using the CRediT taxonomy https://credit.niso.org

\section*{Declarations}

\noindent\textbf{Conflict of interest.} The authors declare no conflict of interest.\\

\noindent\textbf{Code availability.} The simulation code and computed reference results are available from the corresponding author upon reasonable request.

\noindent\textbf{Use of AI tools.} The authors declare that no generative AI or AI-assisted technologies were used in the research or in the preparation of this manuscript.

\section*{References}
% The heading above replaces the built-in heading of thebibliography (suppressed locally).
\begingroup
\renewcommand{\section}[2]{}%

\endgroup

\end{document}